\documentclass[12pt,a4paper]{amsart}
\usepackage[T1]{fontenc}
\usepackage[utf8]{inputenc}
\usepackage{newpxtext}
\usepackage{xcolor}
\usepackage[utf8]{inputenc}
\usepackage{microtype, wrapfig,textcomp,mathrsfs}
\usepackage{microtype,csquotes,comment,textcomp}
\usepackage[cm]{fullpage}
\usepackage{amsmath,amssymb,amsthm}
\usepackage{mathtools}
\usepackage{tikz}
\usetikzlibrary{cd}
\usepackage{enumitem}
\usepackage{booktabs}
\usepackage{xcolor}
\usepackage[
colorlinks=true,
linkcolor=blue!60!black,
citecolor=blue!60!black,
urlcolor=blue!60!black
]{hyperref}

\usepackage[nameinlink,noabbrev]{cleveref}
\theoremstyle{definition}
\newtheorem{definition}{Definition}[section]
\newtheorem{theorem}[definition]{Theorem}
\newtheorem{proposition}[definition]{Proposition}
\newtheorem{lemma}[definition]{Lemma}
\newtheorem{corollary}[definition]{Corollary}
\newtheorem{remark}[definition]{Remark}
\newtheorem{example}[definition]{Example}

\newcommand{\scat}{\operatorname{scat}}
\newcommand{\pscat}{\operatorname{pscat}}

\newcommand{\id}{\operatorname{id}}

\newcommand{\Es}{\mathrm{Es}}
\newcommand{\wEs}{\mathrm{wEs}}
\newcommand{\pwEs}{\mathrm{pwEs}}
\newcommand{\Int}{\mathrm{Int}}
\newcommand{\psTC}{\operatorname{psTC}}
\newcommand{\sTC}{\operatorname{sTC}}
\title{Persistent simplicial LS-Category and Topological Complexity}
\author{Navnath Daundkar and Priyavrat Deshpande}

\address{Indian Institute of Technology Madras}
\email{navnath@iitm.ac.in}

\address{Chennai Mathematical Institute}
\email{pdeshpande@cmi.ac.in}

\begin{document}
\begin{abstract}
In this paper, we introduce and study a persistent variant of
simplicial LS-category. We first establish several computational
tools for simplicial LS-category by obtaining both upper and lower
bounds. In particular, for clique complexes of graphs, we establish
an upper bound in terms of the number of facets of their cores.
We also obtain lower bounds by introducing the notion of weighted
essential simplicial category, which is inspired by the role of
cohomology class weights in the classical (continuous) setting.
We then develop the basic theory of persistent simplicial
LS-category and conclude with some preliminary results and
observations concerning persistent simplicial topological
complexity.
\end{abstract}

\maketitle
	
\section{Introduction}
\label{sec:introduction}
Persistent homology provides a mechanism through which topology
can be brought into the study of data.  
Given a filtration of simplicial complexes (constructed using the given dataset), the homology groups of the individual stages, together with the maps induced by the filtration, give rise to
persistent homology and its associated algebraic invariants
\cite{Carlsson2009,EdelsbrunnerHarer2010}.  
This construction has been remarkably successful, in part because homology is both topologically meaningful and computationally tractable.  
At the same time, homology captures only a portion of the information contained in the underlying homotopy type.  
It is therefore natural to ask whether other homotopy-theoretic invariants can be incorporated into a persistent framework.

The present paper studies this question for two numerical
invariants of homotopy type: Lusternik--Schnirelmann category and
topological complexity.  
Both invariants admit natural simplicial counterparts in which homotopy is replaced by contiguity.  
The resulting theory is genuinely combinatorial.  
In particular, the simplicial LS-category considered here is the strong, or simplicial, notion of categoricality and should not be identified, without further qualification, with the LS-category of the geometric realization.
The simplicial LS-category of a complex was introduced in
\cite{FernandezTerneroMaciasMinuzVilches2016}, building on the strong homotopy theory of simplicial complexes developed by Barmak and Minian \cite{BarmakMinian2012}; the corresponding map-level invariant was developed by Scoville and Swei \cite{ScovilleSwei2017}.
Similarly, discrete topological complexity was introduced by
Fern\'andez-Ternero, Mac\'ias-Virg\'os, Minuz, and Vilches
\cite{FernandezTerneroMaciasVirgosMinuzVilches2018}.  
These constructions provide a natural setting in which homotopy-theoretic complexity can be studied without passing to geometric realizations.

Another approach to studying simplicial LS-category was developed by Scoville and Swei in \cite{ScovilleSwei2017}, where they introduced the notion of essential simplicial category, inspired by Strom's notion of essential category weight in classical LS-category theory \cite{Strom2001}. This invariant detects the essentiality of a simplicial map through its compositions with simplicial maps whose domains have bounded simplicial LS-category. In particular, they showed that the essential simplicial category of a non-null-contiguous map is strictly smaller than the simplicial LS-category of its domain.

Motivated by this approach, we introduce the notion of weighted essential simplicial category, which provides a new tool for obtaining lower bounds for the simplicial LS-category of simplicial maps. Inspired by the role of category weights in classical LS-category theory, our construction incorporates essentiality information into the simplicial setting and yields lower bounds for the simplicial LS-category of a map. Together with the combinatorial upper bounds obtained for clique complexes of graphs in terms of the number of facets of their cores, this provides complementary methods for estimating simplicial LS-category.

A central point in developing persistent versions of such invariants
is that a filtration contains more information than the collection of invariants of its individual stages.  
If $X_a\to X_b$ is a structure map in a filtration, one can ask how the complexity of this particular map behaves, rather than only asking for the complexities of $X_a$ and $X_b$ separately.  
This leads naturally to map-level invariants.  The importance of this viewpoint in persistence
was formalized in the general theory of categorical invariants
developed by M\'emoli, Stefanou, and Zhou \cite{MSZ24}.  Persistent LS-category and persistent
topological complexity provide two continuous instances of this
perspective \cite{MSZ24,MZ25}.  The basic
structural requirements are simple: a map-level invariant should agree
with the corresponding invariant on identity maps and should satisfy a
suitable composition inequality.  These properties allow the invariant
to be evaluated on the structure maps of a persistence object and,
under appropriate notions of interleaving, lead to stability results.

Our goal is to develop the corresponding theory directly in the
simplicial category.  We work throughout with finite simplicial
complexes and simplicial maps, with contiguity playing the role of
homotopy.  We first formulate the simplicial LS-category of a map and
the simplicial topological complexity of a map.  The latter uses the
categorical product of simplicial complexes and the notion of a
Farber subcomplex introduced in the theory of discrete topological
complexity.  For both invariants we establish the identity property,
invariance under contiguity of maps, and the fundamental composition
inequality.  These properties allow us to define persistent
simplicial LS-category and persistent simplicial topological
complexity by applying the corresponding map-level invariant to the
maps in a filtration. 

The main structural result is stability.  We introduce interleavings
of simplicial towers using simplicial maps and contiguity, and compare
them with the associated erosion distance between persistent
invariants.  For persistent simplicial LS-category and persistent
simplicial topological complexity we prove inequalities of the form
\[
d_E\bigl(\pscat_X,\pscat_Y\bigr)
\leq
d_I^{\mathrm{simp}}(X_\bullet,Y_\bullet)\quad \text{and}\quad d_E\bigl(\operatorname{pTC}_X,\operatorname{pTC}_Y\bigr)
\leq
d_I^{\mathrm{simp}}(X_\bullet,Y_\bullet).
\]
The proofs follow the general categorical-invariant philosophy of
\cite{MSZ24}, but are carried out explicitly in the
simplicial setting.  In particular, the proofs use pullbacks of
categorical and Farber subcomplexes along the simplicial maps defining
an interleaving.  Thus the stability statements are formulated and
proved entirely in terms of simplicial maps and contiguity, without
passing to geometric realizations.

The resulting theory gives an array of persistent numerical invariant which
retains information about the way in which the homotopy-theoretic
complexity of a filtration evolves.  On the diagonal one recovers the
ordinary simplicial invariants. 
Away from the diagonal, however, the invariant is attached to an
inclusion between two stages of the filtration.  
This distinction is important in the simplicial setting because contiguity can detect strong homotopy information which is not determined merely by the topological type of the geometric realizations.

We subsequently investigate the behavior of these invariants on
concrete finite simplicial complexes and on filtrations.  In
particular, Vietoris--Rips filtrations provide a natural setting in
which the theory can be connected with computational topology.  The
examples are intended not only to illustrate the definitions, but also
to exhibit phenomena that are invisible from ordinary homology
persistence.  Computational questions, including the possibility of
using combinatorial and discrete Morse-theoretic methods to evaluate
the invariants on filtrations of practical size, are discussed after
the mathematical foundations and examples have been developed.

The paper is organized as follows.  
\Cref{sec:simplicial-ls-category} recalls the simplicial category, contiguity, and the map-level
simplicial LS-category. 
We explore computational aspects, specially in the context of flag complexes in \Cref{sec:bounds}. 
We introduce persistent simplicial LS-category in
\Cref{sec:persistent-scat} and establish its basic properties.
\Cref{sec:stability} develops the corresponding simplicial interleaving theory and proves the stability theorem.  
We then explore examples of persistent simplicial LS-category in \Cref{sec:examples}, including examples arising from filtrations, before turning in \Cref{sec:conclude} to simplicial topological complexity and its persistent version.  
The paper concludes with computational considerations and a discussion of open problems and future directions.
	

\section{Simplicial LS-category of simplicial maps}
	\label{sec:simplicial-ls-category}
	
We begin with the simplicial version of Lusternik--Schnirelmann
category that will be used throughout the paper.  Our approach is
strictly simplicial: homotopies are expressed by contiguity, and
categorical subcomplexes are required to be strongly contractible in
the ambient complex in this sense.  In particular, we do not identify
simplicial LS-category with the ordinary LS-category of the geometric
realization.  Subdivision issues will therefore play no role in the
main arguments.
	
We use the normalized convention, so that a categorical complex or map has category zero.  
All simplicial complexes in this section are finite and nonempty.

The simplicial LS-category used in this paper is not a new invariant.
It was introduced for simplicial complexes by Fernández-Ternero, Macías-Virgós, and Vilches \cite{FernandezTerneroMaciasVilches2015}, building on the notion of strong homotopy type developed by Barmak and Minian
\cite{BarmakMinian2012}.  
The corresponding category of a simplicial map was subsequently developed by Scoville and Swei \cite{ScovilleSwei2017}.  
We recall the relevant definitions and properties in a form convenient for the persistent theory developed below.	
	
\subsection{Simplicial background}\label{subsec: simpl}	We first recall contiguity.
	
	\begin{definition}
		\label{def:elementary-contiguity}
		Let $K$ and $L$ be simplicial complexes and let
		$f,g\colon K\to L$ be simplicial maps.  We say that $f$ and $g$
		are \emph{elementarily contiguous}, and write $f\sim_c^1 g$, if
		for every simplex $\sigma$ of $K$, the union
		$f(\sigma)\cup g(\sigma)$ is a simplex of $L$.
	\end{definition}
	
	\begin{definition}
		\label{def:contiguity}
		Two simplicial maps $f,g\colon K\to L$ are
		\emph{contiguous}, written $f\sim_c g$, if there is a finite
		sequence of simplicial maps $f=f_0,f_1,\ldots,f_m=g$ such that
		$f_{i-1}\sim_c^1 f_i$ for every $i$.
	\end{definition}
	
	Thus $\sim_c$ is the equivalence relation generated by elementary
	contiguity.  We will use the following standard compatibility without
	further comment.
	
	\begin{lemma}
		\label{lem:contiguity-composition}
		Let $f,g\colon K\to L$ and $h\colon L\to M$ be simplicial maps.
		If $f\sim_c g$, then $h\circ f\sim_c h\circ g$.  Similarly, if
		$h,k\colon L\to M$ satisfy $h\sim_c k$, then
		$h\circ f\sim_c k\circ f$.
	\end{lemma}
	
	\begin{proof}
		It suffices to consider elementary contiguity.  If
		$f\sim_c^1 g$, then for every simplex $\sigma$ of $K$,
		$f(\sigma)\cup g(\sigma)$ is a simplex of $L$.  Since $h$ is
		simplicial, $h(f(\sigma))\cup h(g(\sigma))$ is a simplex of $M$.
		Hence $h\circ f\sim_c^1 h\circ g$.  The second assertion is
		analogous.  Passing to finite contiguity sequences gives the result.
	\end{proof}
	
	For a vertex $v$ of $L$, we denote by $c_v\colon K\to L$ the
	constant simplicial map with value $v$.
	
	\begin{definition}
		\label{def:categorical-subcomplex}
		Let $A$ be a simplicial subcomplex of $K$.  We say that $A$ is
		\emph{categorical in $K$} if the inclusion
		$\iota_A\colon A\hookrightarrow K$ is contiguous to a constant
		simplicial map.
	\end{definition}
	
	Thus categoricality here is a simplicial, or strong, notion.  It is
	stronger than merely requiring the geometric realization of $A$ to
	be contractible in the realization of $K$.
	
	\begin{lemma}
		\label{lem:restriction-contiguity}
		Suppose that $f,g\colon K\to L$ satisfy $f\sim_c g$, and let
		$A\subseteq K$ be a simplicial subcomplex.  Then
		$f|_A\sim_c g|_A$.
	\end{lemma}
		
	We can now define simplicial LS-category.
	
	\begin{definition}
		\label{def:simplicial-ls-category}
		Let $K$ be a simplicial complex.  The \emph{simplicial
			LS-category} of $K$, denoted by $\scat(K)$, is the least integer
		$n\geq0$ for which $K$ admits a cover by simplicial subcomplexes
		$K_0,\ldots,K_n$, each of which is categorical in $K$.
	\end{definition}
	
	The minimum exists for every finite simplicial complex: every
	vertex spans a categorical subcomplex, and the vertices cover $K$.
	
	\begin{proposition}
		\label{prop:scat-zero}
		For a simplicial complex $K$, the following are equivalent:
		\begin{enumerate}[label=(\roman*)]
			\item $\scat(K)=0$;
			\item $\id_K$ is contiguous to a constant simplicial map;
			\item $K$ is categorical in itself.
		\end{enumerate}
	\end{proposition}
	
	\begin{proof}
		The equivalence of (i) and (iii) follows immediately from the
		definition.  Since the inclusion of $K$ into itself is
		$\id_K$, conditions (ii) and (iii) are identical.
	\end{proof}
	
This is equivalent to saying that $K$ be strongly contractible in the simplicial sense. 	
	We will also use the following basic invariance.

We say that two complexes $K$ and $L$ are simplicially homotopy equivalent if there are simplicial maps $f\colon K\to L$ and $g\colon L\to K$ such that $g\circ f\sim_c\id_K$ and
$f\circ g\sim_c\id_L$.	
	
	\begin{proposition}
		\label{prop:scat-homotopy-invariance}
		Suppose that $K$ and $L$ are simplicially homotopy equivalent.  
		Then $\scat(K)=\scat(L)$.
	\end{proposition}
	
	\begin{proof}
		We prove $\scat(K)\leq\scat(L)$.  Let
		$L=L_0\cup\cdots\cup L_n$ be a categorical cover realizing
		$\scat(L)=n$.  Put $K_i=f^{-1}(L_i)$.  These are simplicial
		subcomplexes and they cover $K$.
		
		Since $L_i$ is categorical in $L$, its inclusion is contiguous to
		a constant map.  Hence $f|_{K_i}$ is contiguous to a constant map
		in $L$.  Post-composing with $g$ shows that
		$g\circ f|_{K_i}$ is contiguous to a constant map in $K$.
		Since $g\circ f\sim_c\id_K$, restriction gives
		$\id_K|_{K_i}\sim_c g\circ f|_{K_i}$.  Thus every $K_i$ is
		categorical in $K$, and consequently $\scat(K)\leq n$.
		
		Interchanging $K$ and $L$ gives the reverse inequality.
	\end{proof}

	The map-level version of LS-category is the fundamental object for the persistent construction.
	
	\begin{definition}
		
		\label{def:categorical-map}
		Let $f\colon K\to L$ be a simplicial map and let $A\subseteq K$
		be a simplicial subcomplex.  We say that $f$ is
		\emph{categorical on $A$} if $f|_A$ is contiguous to a constant
		simplicial map $A\to L$.
	\end{definition}
	
	\begin{definition}
		\label{def:map-simplicial-ls-category}
		Let $f\colon K\to L$ be a simplicial map.  The \emph{simplicial
			LS-category of $f$}, denoted by $\scat(f)$, is the least integer
		$n\geq0$ for which $K$ can be covered by simplicial subcomplexes
		$K_0,\ldots,K_n$ such that $f$ is categorical on every $K_i$.
	\end{definition}
	
	Again the minimum exists because the vertices of $K$ form a
	categorical cover for every simplicial map.
	The map-level definition contains the ordinary simplicial
	LS-category as the special case of the identity map.
	
	\begin{proposition}[Proposition ~7 of \cite{ScovilleSwei2017}]
		\label{prop:identity-map-category}
		For every simplicial complex $K$,
		$\scat(\id_K)=\scat(K)$.
	\end{proposition}
		
	At the other extreme, constant maps have category zero.
	
	\begin{proposition}
		\label{prop:constant-map-category}
		If $c\colon K\to L$ is constant, then $\scat(c)=0$.
	\end{proposition}

The map category is insensitive to replacing a map by a contiguous one \cite[Proposition 11]{ScovilleSwei2017}.
	
	\begin{proposition}
		\label{prop:map-category-contiguity}
		Let $f,g\colon K\to L$ be simplicial maps.  If $f\sim_c g$, then
		$\scat(f)=\scat(g)$.
	\end{proposition}
	
	\begin{proof}
		Suppose $K=K_0\cup\cdots\cup K_n$ is a categorical cover for $f$.
		For every $i$, we have $f|_{K_i}\sim_c c_i$ for some constant map
		$c_i$.  By restriction and transitivity of contiguity,
		$g|_{K_i}\sim_c f|_{K_i}\sim_c c_i$.  Hence the same cover is
		categorical for $g$, giving $\scat(g)\leq\scat(f)$.  Interchanging
		$f$ and $g$ gives the reverse inequality.
	\end{proof}
	
	The following composition inequality is the key algebraic property
	of the map-level invariant.
	
	\begin{theorem}
		\label{thm:composition-inequality}
		Let $f\colon K\to L$ and $g\colon L\to M$ be simplicial maps.
		Then
		\[
		\scat(g\circ f)\leq
		\min\{\scat(f),\scat(g)\}.
		\]
	\end{theorem}
	
	\begin{proof}
		This is \cite[Proposition~8]{ScovilleSwei2017}.  We recall the argument since this inequality will be the basic algebraic input for the persistent theory.
		Let $\scat(f)=n$, and choose a categorical cover
		$K=K_0\cup\cdots\cup K_n$ for $f$.  On each $K_i$,
		$f|_{K_i}$ is contiguous to a constant map.  Post-composition with
		$g$ preserves contiguity, so $g\circ f$ is categorical on each
		$K_i$.  Thus $\scat(g\circ f)\leq\scat(f)$.
		
		Conversely, let $\scat(g)=m$, and choose a categorical cover
		$L=L_0\cup\cdots\cup L_m$ for $g$.  Set
		$K_j=f^{-1}(L_j)$.  These subcomplexes cover $K$.  On $K_j$,
		the map $g\circ f$ is the composite of $f|_{K_j}$ with a map
		contiguous to a constant on $L_j$, and is therefore categorical.
		Hence $\scat(g\circ f)\leq\scat(g)$.  Combining the two estimates
		gives the result.
	\end{proof}
	
	The composition inequality has an immediate interpretation: making a map simpler either before or after composition cannot increase its simplicial LS-category.
	We state this explicit as a corollary. 
	
	\begin{corollary}
		\label{cor:composition-monotonicity}
		For simplicial maps $f\colon K\to L$,
		$h\colon K'\to K$, and $g\colon L\to M$, one has
		$\scat(f\circ h)\leq\scat(f)$ and
		$\scat(g\circ f)\leq\scat(f)$.
	\end{corollary}

\begin{corollary}[Corollary 12 of \cite{ScovilleSwei2017}]
		\label{cor:homotopy-equivalence-category}
		If $f\colon K\to L$ is a simplicial homotopy equivalence, then
		\[
		\scat(f)=\scat(K)=\scat(L).
		\]
\end{corollary}

	Finally, the zero-category case behaves as expected under
	composition.
	
	\begin{proposition}
		\label{prop:zero-category-composition}
		Let $f\colon K\to L$ and $g\colon L\to M$ be simplicial maps.  If
		either $\scat(f)=0$ or $\scat(g)=0$, then
		$\scat(g\circ f)=0$.
	\end{proposition}

We now relate the simplicial category of a map to a relative version of the simplicial category of a complex \cite[Proposition 14]{ScovilleSwei2017}. 

\begin{definition}
	Let $A\subset K$ be a subcomplex. 
The subspace simplicial category of $A$ in $K$, denoted $\scat_K(A)$, is the least integer $n$ such that there exists a cover $U_0,\dots, U_n$ of $A$ and each $U_i$ is categorical in $K$. 
\end{definition}

\begin{proposition}
	Let $i:A\to K$ be the inclusion of a subcomplex. Then
	$\scat(i) = \scat_K(A)$. 
\end{proposition}

We conclude with a few small observations whose purpose is to distinguish the category of a map from the categories of its source and target.
The examples show that the map-level quantity cannot, in general, be recovered from the simplicial LS-categories of the source and target alone.
	
	\begin{example}
		\label{ex:categorical-map-simplex}
		Let $K$ be a simplicial complex and let $\iota\colon K\hookrightarrow\Delta^m$ be a simplicial map whose 		image is contained in a simplex.  
		Then $\scat(\iota)=0$.
		
		Indeed, any two simplicial maps into a simplex are elementarily contiguous: the union of their images on every simplex is still a simplex.  
		In particular, $\iota$ is contiguous to a constant map. 		
		The source $K$ can have arbitrarily large simplicial LS-category.
	\end{example}
	
	\begin{example}
		\label{ex:discrete-source}
	Let $D_m$ be the simplicial complex consisting of $m\geq2$ vertices.
		Then $\scat(D_m)=m-1$ in the normalized convention, since, every categorical subcomplex can have at most $1$ vertex.  
		
		On the other hand, let $K$ be a connected simplicial complex containing 	$D_m$ as a subcomplex.  
		The inclusion
		$\iota\colon D_m\hookrightarrow K$ has $\scat(\iota)=0$.
		To see this, choose a vertex $v$ of $K$.  
		Since the domain has no positive-dimensional simplices, a simplicial map from $D_m$ to
		$K$ can be changed one vertex at a time through elementary
		contiguities along edge paths in $K$, until it becomes the constant
		map at $v$.
		
	\end{example}
	
	\begin{example}
		\label{ex:identity-versus-map}
		Let $K$ be a triangulation which is not strongly contractible, but  admits a simplicial map $f\colon K\to L$ contiguous to a
		constant map.  Then $\scat(f)=0$, whereas
		$\scat(\id_K)=\scat(K)>0$.
	\end{example}
\begin{definition}\label{strong homotopy}
    Two simplicial complexes $K$ and $L$ have the same strong homotpoy tyep, denoted $K\sim L$, if there are simplicial maps $f:K\to L$ and $g:L\to K$ such that $g\circ f\sim 1_K$ and $f\circ g\sim 1_L$.
    In this case, the map $f$ is called the strong homotopy equivalence. 
    Furthermore, a core of the complex $K$ is a subcomplex $K^c$ which has the same strong homotopy type as that of $K$ and no proper subcomplex of $K^c$ has this property. 
\end{definition}	

\begin{proposition}\label{sht invariant}
    Let $f:K\to L$ be a simplicial map between to complexes. 
    Suppose $e_K:K^c\to K$ and $e_L:L^c\to L$ are strong homotopy inclusions, with retractions $r_K:K\to K^c$ and $r_L: L\to L^c$. 
    Then
    \[\scat(f) = \scat(r_L\circ f\circ e_K). \]
\end{proposition}

\begin{proof}
Since strong homotopy inclusions are strong homotopy equivalences, we have
$e_K\circ r_K\simeq_c \id_K$ and $e_L\circ r_L\simeq_c \id_L.$
By the homotopy invariance of simplicial LS-category and the fact that composition with simplicial maps cannot increase simplicial LS-category, we obtain
\[
\scat(r_L\circ f\circ e_K)\leq \scat(f).
\]
On the other hand, using the above contiguity relations, we have
$f\simeq_c e_L\circ r_L\circ f\circ e_K\circ r_K$.
Hence, using \Cref{cor:composition-monotonicity} we obtain
\[
\scat(f)
=\scat(e_L\circ r_L\circ f\circ e_K\circ r_K)
\leq \scat(r_L\circ f\circ e_K).
\]
Combining the two inequalities gives the desired equality.
\end{proof}
\begin{remark}
    Simplicial LS-category is a strong homotopy invariant. 
\end{remark}

\section{Computational aspects}\label{sec:bounds}
In this section we focus on ways to compute the simplicial LS-category of (simplicial) maps, with particular emphasis on (maps between) flag complexes.
For notations and terminology regarding strong homotopy theory of flag complexes and that of graph theory we refer to \cite{adamszek}. 

\subsection{Upper bounds} 
We begin our investigation by first computing upper bounds. 
Without loss of generality assume that $K=\mathrm{Cl}(G)$ and $L=\mathrm{Cl}(H)$, where $G, H$ are finite simple graphs. 

\begin{lemma}
    Let $f:K\to L$ be a simplicial map. 
    For a subcomplex $U$ of $K$ and a vertex $w$ of $L$, the restriction $f|_U$ is contiguous to the constant map at $w$ if and only if $f(V(U))\subseteq N_H[w]$. 
\end{lemma}

Recall that a vertex $v$ of a graph $G$ is dominated by another vertex $w$ if $N[v]\subseteq N[w]$. 
It is also well-known that $K\setminus v$ is obtained by an elementary strong collapse, as such it is strong homotopy equivalent to $K$. 
A graph $G$ is dismantlable, if it reduces to a single vertex by repeatedly deleting dominated vertices. 
This graph condition is equivalent to $\mathrm{Cl}(G)$ being strongly collapsible. 
In general, the iterative process of removing dominated vertices of $G$, such that no more are left, produces a graph $G'$ whose clique complex is a core of $\mathrm{Cl}(G)$. 

\begin{proposition}\label{prop: 3 simplices}
    Let $G$ be a connected graph. The union of any $3$ simplices is categorical in $K:=\mathrm{Cl}(G)$. 
\end{proposition}
\begin{proof}
    Consider $U = \sigma_1\cup \sigma_2\cup\sigma_3$, which need not be an induced subcomplex  of $K$. 
    The proof is based on cases that describe how these $3$ simplices intersect. 
    In each case we construct a map $h:U\to K$ which is contiguous to both $1_U$ and a constant map. 
    Recall that the nerve of a union of subcomplexes is an abstract simplicial complex whose vertices correspond to these subcoumplexes and the simplices correspond to nonempty intersections.

    \noindent\textbf{Case 1}: The nerve of $U$ is disconnected. 
    Hence, each connected component is either a simplex or two intersecting simplices. 
    In either case each component contracts to a (shared) vertex. 
    Since $K$ is connected these vertices move along paths in $K$ until they agree. 
    Hence, the inclusion of $U$ is null contiguous. 

    \noindent\textbf{Case 2}: Nerve is the path on $2$ vertices. 
    Without the loss of generality, let $\sigma_1\cap\sigma_2$ and $\sigma_2\cap\sigma_3$ be the only nonempty intersections and let $a$ be a vertex in the former intersection and $b$ be a vertex of the latter. 
    Let $h$ send $\sigma_1$ to $a$ and $\sigma_2, \sigma_3$ to $b$. 
    Hence $h(U)\subseteq \langle 1, 2\rangle$, it is clearly null contiguous. 

    \noindent\textbf{Case 3}: All the three simplices intersect pairwise. 
    If all of them share a common vertex then $U$ is a cone and $1_U$ is null contiguous. 
    Otherwise choose vertices $ a\in \sigma_1\cap\sigma_2, b\in \sigma_2\cap\sigma_3$ and $c\in\sigma_1\cap\sigma_3$. 
    Note that $\{a, b, c\}$ are pairwise adjacent vertices in $K$, hence they span a $2$-simplex. 
    So, define $h$ so that the image lies inside this triangle, making it null contiguous. 
\end{proof}
The reader can verify that $3$ is the optimal number. 
For example, in a $4$-cycle the union of all the $4$ edges is not categorical in the clique complex. 

\begin{theorem}\label{thm: upper bound}
    Let $f:K\to L$ be a simplicial map between two clique complexes.
    Denote by $m_K, m_L$ the minimum number of facets of core of $K$ and $L$ respectively. Then, 
    \[\scat(f) \leq \left\lceil \frac{\min (m_K, m_L)}{3}\right\rceil - 1.\]
\end{theorem}

\begin{proof}
    Without loss of generality let $K$ and $L$ be core complexes. 
    Group the facets of $L$ in triples. 
    For each group, take the union of those facets of $K$ that are mapped to the given group. 
    Call these subcomplexes $A_1, A_2, \dots$ etc. 
    Now, $f$ restricted to any of $A_i$'s factors through a triple of simplices of $L$. 
    Hence, $A_i$'s form a categorical cover of $K$ containing $\lceil m_L/3\rceil$ subcomplexes. 

    On the other hand, grouping facets of $K$ in triples gives a categorical cover of size $\lceil m_K/3 \rceil$. 
    The result now follows. 
\end{proof}

We derive one more upper bound. 
Notation as before, we may assume that $K = \mathrm{Cl}(G)$ and $L= \mathrm{Cl}(H)$ are cores. 
For each facet $\sigma$ of $K$, consider the following subgraph of $H$
\[W_{\sigma} := \bigcap_{x\in\sigma} N_H[f(x)].\]
The reader can verify that every vertex of $f(\sigma)$ lies in $W_{\sigma}$ and the union of the subgraphs over all facets of $K$ covers the graph $H$.
Denote by $D\subseteq V(H)$ a minimum hitting set for the family $\{ W_{\sigma}:\sigma\in\mathcal{F}(K)\}$ and $\tau$ be its cardinality, the hitting number. 

\begin{theorem}\label{hitting}
    Given a simplicial map $f: K\to L$, and with the notation as above we have
    \[\scat(f) \leq \tau-1. \]
\end{theorem}
\begin{proof}
    Given a simplex $\eta$ of $K$ and a vertex $z$ of $L$, the subset $f(\eta)\cup \{z\}$ forms a simplex in $L$ if and only if every vertex of $\eta$ is mapped to the closed neighborhood $N_H[z]$. 
    Consider the following induced subcomplex of $K$:
    \[U_z := K[f^{-1}(N_H[z])]. \]
    Observe that $U_z$ is precisely the simplicial preimage of the closed star of $z$. 
    Hence, $f$ restricted to $U_z$ is directly contiguous to the constant map at $z$. 
    
    A facet $\sigma$ of $K$ belongs to $U_z$ exactly when $z\in W_{\sigma}$. 
    Therefore, the set of $z$'s such that the union of $U_z$'s covers $K$ is a hitting set for the collection $W_{\sigma}$. 
    The existence of a minimum hitting set establishes the result.   
\end{proof}

\subsection{Lower bounds}
Recall that the essential simplicial category of a
simplicial map $F\colon L\to P$, denoted by $\Es(F)$,
is defined by
$$
\Es(F)=\max\left\{n\geq 0\ \middle|\
F\circ h\sim *
\text{ for every simplicial map }
h\colon M\to L
\text{ with }\scat(M)\leq n
\right\}.
$$
We refer to \cite[Definition 31]{ScovilleSwei2017} for this
definition. We shall use the following properties
established in \cite[Proposition 33 and Corollary 35]
{ScovilleSwei2017}:
\begin{enumerate}
    \item If $F\colon L\to P$ and
    $h\colon M\to L$ are simplicial maps, then
    $\Es(F)\geq n$ implies
    $F\circ h\sim *$ whenever $\scat(h)\leq n$.

    \item If $F\colon L\to P$ and
    $h\colon M\to L$ are simplicial maps such that
    $F\circ h\not\sim *$, then
    $$
    \Es(F\circ h)\geq\Es(F).
    $$
\end{enumerate}

We now introduce a weighted version of the essential
simplicial category of a map.

\begin{definition}\label{def:weighted-essential-scat}
Let $f\colon K\to L$ be a simplicial map. The
\emph{weighted essential simplicial category} of $f$,
denoted by $\wEs(f)$, is defined by
$$
\wEs(f):=
\sup\left\{
\Es(F)\ \middle|\
F\colon L\to P \text{ is a simplicial map and }
F\circ f\not\sim *
\right\},
$$
where the supremum is taken over all finite simplicial
complexes $P$ and simplicial maps $F\colon L\to P$.
If $f\sim *$, we set $\wEs(f)=0$.
\end{definition}

The condition $F\circ f\not\sim *$ ensures that
$F\not\sim *$. Hence, by
\cite[Proposition 32]{ScovilleSwei2017}, each term
$\Es(F)$ appearing in the supremum is finite.

We first establish the basic properties of this
invariant.

\begin{proposition}\label{prop:wEs-basic}
Let $f\colon K\to L$ be a simplicial map. Then the
following statements hold.
\begin{enumerate}
    \item If $f\sim f'$, then
    $\wEs(f)=\wEs(f')$.

    \item If $f\sim *$, then $\wEs(f)=0$.

    \item If $f\not\sim *$, then
    $\wEs(f)<\scat(f).$
    In particular, for every simplicial map $f$,
    $\wEs(f)\leq\scat(f).$
\end{enumerate}
\end{proposition}

\begin{proof}
(1) Suppose that $f\sim f'$. For every simplicial map
$F\colon L\to P$, we have
$F\circ f\sim F\circ f'.$
Consequently, $F\circ f\not\sim *$ if and only if
$F\circ f'\not\sim *$. Thus the collections of maps
appearing in the definitions of $\wEs(f)$ and
$\wEs(f')$ are identical. It follows that
$\wEs(f)=\wEs(f')$.

(2) This follows immediately from
Definition~\ref{def:weighted-essential-scat}.

(3) Suppose that $f\not\sim *$, and let
$F\colon L\to P$ be a simplicial map such that
$F\circ f\not\sim *$. We claim that
$\Es(F)<\scat(f).$
Indeed, if $\Es(F)\geq\scat(f)$, then the
characterization of essential simplicial category
given in \cite[Proposition 33]{ScovilleSwei2017}
implies that $F\circ f\sim *$, since
$\scat(f)\leq\Es(F)$. This contradicts our choice
of $F$.

Therefore, $\Es(F)<\scat(f)$ for every map $F$
appearing in the definition of $\wEs(f)$. Taking
the supremum gives
$\wEs(f)<\scat(f).$
The last assertion follows from this inequality
together with part (2), since $\scat(f)=0$ if and
only if $f\sim *$.
\end{proof}

The following theorem establishes the composition
inequality for the weighted essential simplicial
category.

\begin{theorem}\label{thm:wEs-composition}
Let $f\colon K\to L$ and $g\colon M\to K$ be
simplicial maps. Then
$$
\wEs(f\circ g)\leq
\min\{\wEs(f),\wEs(g)\}.
$$
\end{theorem}

\begin{proof}
If $f\circ g\sim *$, then the result follows from
Proposition~\ref{prop:wEs-basic} and the nonnegativity
of $\wEs(f)$ and $\wEs(g)$. We may therefore assume
that $f\circ g\not\sim *$.

Let $F\colon L\to P$ be any simplicial map such that
$F\circ f\circ g\not\sim *.$
In particular, $F\circ f\not\sim *$. Hence, by the
definition of $\wEs(f)$, we have
$\Es(F)\leq\wEs(f).$

On the other hand, the composition inequality for
essential simplicial category
\cite[Corollary 35]{ScovilleSwei2017} gives
$\Es(F\circ f)\geq\Es(F).$
Since $(F\circ f)\circ g\not\sim *$, the map
$F\circ f\colon K\to P$ is admissible in the
definition of $\wEs(g)$. Therefore,
$\Es(F)\leq\Es(F\circ f)\leq\wEs(g).$
Combining these inequalities, we obtain
$\Es(F)\leq
\min\{\wEs(f),\wEs(g)\}.$
Taking the supremum over all simplicial maps
$F\colon L\to P$ satisfying
$F\circ f\circ g\not\sim *$ proves the result.
\end{proof}

For a simplicial complex $K$, we define
$$\wEs(K):=\wEs(\id_K).$$

\begin{corollary}\label{cor:wEs-strong-homotopy}
Let $f\colon K\to L$ be a strong homotopy
equivalence. Then
$$
\wEs(f)=\wEs(K)=\wEs(L).
$$
In particular, $\wEs(K)$ is an invariant of the
strong homotopy type of $K$.
\end{corollary}

\begin{proof}
Since $f$ is a strong homotopy equivalence, there
exists a simplicial map $g\colon L\to K$ such that
$g\circ f\sim\id_K$ and $f\circ g\sim\id_L.$
By Theorem~\ref{thm:wEs-composition} and
Proposition~\ref{prop:wEs-basic}, we obtain
$\wEs(K)=\wEs(g\circ f)
\leq\min\{\wEs(f),\wEs(g)\}$
and
$\wEs(L)=\wEs(f\circ g)
\leq\min\{\wEs(f),\wEs(g)\}.$
On the other hand, applying
Theorem~\ref{thm:wEs-composition} to
$f=\id_L\circ f=f\circ\id_K$, we have
$\wEs(f)\leq
\min\{\wEs(K),\wEs(L)\}.$
Thus,
$\wEs(f)=\wEs(K)=\wEs(L),$
as required.
\end{proof}


\section{Persistent Simplicial LS-Category}
\label{sec:persistent-scat}


Persistence theory studies the evolution of topological information across a
family of spaces rather than at an individual space. From a categorical
perspective, a persistent object is a functor from a parameter poset to a category: for example persistent topological space is a collection of spaces
$X_\bullet = \{X_t\}_{t\in P}$,
indexed by elements of poset $P$ and structure maps
$\varphi_t^s : X_t \longrightarrow X_s$, for $t\leq s$,
satisfying the usual identity and composition conditions. 
Classical persistent homology is obtained by applying homology to a diagram indexed by a linear chain and structure maps being inclusions. 
The resulting sequence of homology modules (or vector spaces) is called as a persistence module. 
However, the categorical viewpoint adapted here allows persistence constructions based on invariants other than homology.

A systematic treatment of persistent invariants beyond persistent homology was developed by M\'emoli, Stefanou, and Zhou \cite{MSZ24}. 
In particular, they introduced a persistent version of the Lusternik--Schnirelmann category and established its stability. 
Their framework shows that classical numerical invariants of topological spaces can, under suitable conditions, be lifted to invariants of persistent spaces. 
We will use this work as the principal point of comparison for the persistent invariant constructed below.

Persistence need not, moreover, be restricted to filtrations and inclusions. 
Dey, Fan, and Wang \cite{DFW14} developed computational methods for persistent homology associated with sequences of general simplicial maps. 
Their work provides a useful precedent for treating simplicial maps themselves as the structure maps in a persistence construction, rather than replacing them by inclusions.

The construction in this paper follows this latter viewpoint in the
setting of simplicial LS-category. 
The map-level invariant introduced above, assigns a numerical value to a simplicial map $f\colon K\longrightarrow L$,
namely $\scat(f)$. Thus, given a simplicial filtration $\{X_{\bullet}\}$, 
we will consider, for $i\leq j$, the category of the structure maps
$X_i\hookrightarrow X_j$
rather than only the categories of the individual complexes $X_i$ and
$X_j$. This leads naturally to a persistent invariant whose basic data are
the map-level categories $\scat(X_i\longrightarrow X_j)$.
The simplicial and contiguity-based nature of this construction is the
essential distinction from the persistent LS-category considered in
\cite{MSZ24}.

\subsection{Persistent simplicial LS-category}
\label{sec:pscat def}
We now lift the simplicial LS-category of maps to the setting of
persistence. The construction follows the general principle that a
categorical invariant of maps can be evaluated on the structure maps of a
persistent object; this viewpoint was developed systematically for
persistent topological invariants by M\'emoli, Stefanou, and Zhou
\cite{MSZ24}. Our setting is different in that the underlying objects are
simplicial complexes and the categorical invariant is defined using
contiguity. In particular, the resulting invariant is intrinsically
simplicial and is invariant under simplicial homotopy in the sense of
contiguity.

Let $P$ be a partially ordered set. A simplicial filtration indexed by $P$ is a functor
\[
X_\bullet:P\longrightarrow \mathbf{sComp},
\]
where $\mathbf{sComp}$ denotes the category of simplicial complexes and simplicial maps.
Note that the accurate term would have been a persistent object in the category of simplicial complexes, however, we stick to the slightly misleading term for brevity. 
The principal case considered for real-life applications is a filtration by inclusions,
$X_s\subseteq X_t$ for $ s\leq t$,
in which case the structure maps $\iota_s^t$ for $s\leq t$ are inclusions. 
We choose formulate the LS-category construction using non-inclusion structure maps since the map-level simplicial LS-category of \Cref{sec:simplicial-ls-category} is defined for arbitrary simplicial maps. 
This is also consistent with the broader persistence framework in which persistence may be induced by sequences of simplicial
maps rather than only by inclusions; see, for example, the treatment of simplicial-map persistence in \cite{DFW14}.

\begin{definition}
	\label{def:persistent-scat}
	Let $X_\bullet=\{X_t\}_{t\in P}$ be a simplicial filtration. The
	\emph{persistent simplicial LS-category} of $X_\bullet$ is the function
	\[
	\pscat_{X}: \Int(P)\longrightarrow
	\mathbb{Z}_{\geq 0}	
    \
	\text{ defined by }
\
	\pscat_{X}([s,t])
	=
	\scat(\iota_s^t),
	\ s\leq t,
	\]
	where $\operatorname{Int}(P)$ denotes the set of intervals
	$\Int(P)=\{[s,t]\mid s\leq t\}$.
\end{definition}

Thus the persistent simplicial LS-category assigns a value to every
interval of the parameter set. 
The value at $[s,t]$ measures the simplicial LS-category of the map carrying the earlier stage $X_s$ into the later stage $X_t$.

This definition is the simplicial analogue of the persistent LS-category construction of \cite{MSZ24}, where the LS-category of the transition map between two spaces in a persistent space is used to define the value of the persistent invariant. 
The essential difference here is that continuous maps and ordinary homotopy are replaced by simplicial maps and
contiguity.
The following result is straightforward. 

\begin{proposition}
	\label{prop:diagonal}
	For every $t\in P$,
$\pscat_{X}([t,t])=\scat(X_t)$.
\end{proposition}

The composition inequality for the simplicial LS-category of maps gives the fundamental property of the persistent invariant.

\begin{proposition}
	\label{prop:persistent-composition}
	Let $s\leq t\leq u$. Then
	\[
	\pscat_{X}([s,u])
	\leq
	\min\left\{
	\pscat_{X}([s,t]),
	\pscat_{X}([t,u])
	\right\}.
	\]
\end{proposition}

\begin{proof}
	The structure maps satisfy
	$\iota_s^u=\iota_t^u\circ\iota_s^t$.
	Hence Theorem~\ref{thm:composition-inequality} gives
	\[
	\scat(\iota_s^u)
	\leq
	\min\left\{
	\scat(\iota_s^t),
	\scat(\iota_t^u)
	\right\}.
	\]
	The result follows from the definition of
	$\pscat_{X}$.
\end{proof}

In particular, once a structure map becomes contiguous to a constant
map, all composites through it have zero simplicial LS-category.

\begin{corollary}
	\label{cor:zero-propagation}
	Let $s\leq t\leq u$. If
	$\pscat_{X}([s,t])=0$ or$\pscat_{X}([t,u])=0$, 
	then
	\[
	\pscat_{X}([s,u])=0.
	\]
\end{corollary}

The zero-category condition has a direct simplicial interpretation.

\begin{proposition} \label{prop:zero-characterization}
	For $s\leq t$, $\pscat_{X}([s,t])=0$
	if and only if the structure map $\iota_s^t$ is contiguous to a constant simplicial map.
\end{proposition}

\begin{proof}
	By definition,
	$\pscat_{X}([s,t])
	=
	\scat(\iota_s^t$).
	The assertion therefore follows from the zero-category characterization
	for simplicial maps.
\end{proof}

Thus a zero value does not merely indicate that one of the two endpoint
complexes is strongly contractible. Rather, it says that the particular
map from the earlier stage to the later stage becomes trivial up to
contiguity. This distinction is essential in the persistent setting.

The ordinary simplicial LS-category is invariant under simplicial
homotopy equivalence, and the map-level category is invariant under
contiguity. We now establish the corresponding invariance for the
persistent invariant.

We first specify the appropriate notion of equivalence for simplicial
filtrations. Let
$
X_\bullet:P\longrightarrow\mathbf{sComp},
Y_\bullet:P\longrightarrow\mathbf{sComp}$
be simplicial filtrations. A morphism
$
f_\bullet:X_\bullet\longrightarrow Y_\bullet
$
consists of simplicial maps
$f_t:X_t\longrightarrow Y_t$
such that, for every $s\leq t$,
$f_t\circ\iota_s^t
=
\eta_s^t\circ f_s$,
where $\eta_s^t:Y_s\to Y_t$ denotes the structure map of
$Y_\bullet$.

\begin{definition}
	\label{def:filtration-homotopy-equivalence}
	Two simplicial filtrations $X_\bullet$ and $Y_\bullet$ are
	\emph{simplicially homotopy equivalent} if there are morphisms
	$f_\bullet:X_\bullet\longrightarrow Y_\bullet$,
	and 
	$g_\bullet:Y_\bullet\longrightarrow X_\bullet$
	such that, for every $t\in P$,
	$g_t\circ f_t\sim_c\id_{X_t}$
	  and 
	$f_t\circ g_t\sim_c\id_{Y_t}$.
	
\end{definition}

The maps $f_t$ and $g_t$ need not be inverse simplicial maps. What is
required is that they are inverse up to contiguity at every filtration
level and that the maps assemble into morphisms of filtrations.

\begin{theorem}
	\label{thm:persistent-homotopy-invariance}
	Let $X_\bullet$ and $Y_\bullet$ be simplicially homotopy equivalent
	simplicial filtrations. Then
	\[
	\pscat_{X}([s,t])
	=
	\pscat_{Y}([s,t])
	\]
	for every $s\leq t$.
\end{theorem}

\begin{proof}
	Let $f_\bullet:X_\bullet\longrightarrow Y_\bullet$, and $g_\bullet:Y_\bullet\longrightarrow X_\bullet$
	be morphisms realizing the simplicial homotopy equivalence. Write
	$\iota_s^t:X_s\longrightarrow X_t$,
	$\eta_s^t:Y_s\longrightarrow Y_t$
	for the respective structure maps.
	
	Naturality gives the commutative relation
	$f_t\circ\iota_s^t
	=
	\eta_s^t\circ f_s$.
	Hence
	$\eta_s^t
	\sim_c
	f_t\circ\iota_s^t\circ g_s$, since
	$f_s\circ g_s\sim_c\id_{Y_s}$.
	More explicitly, compatibility of contiguity with composition gives
	\[
	f_t\circ\iota_s^t\circ g_s
	\sim_c
	\eta_s^t\circ f_s\circ g_s
	\sim_c
	\eta_s^t.
	\]
	By contiguity invariance of the category of a simplicial map, we get
	\[
	\scat(\eta_s^t)
	=
	\scat(f_t\circ\iota_s^t\circ g_s).
	\]
	Applying the composition inequality twice, we get
	$\scat(\eta_s^t)
	\leq
	\scat(\iota_s^t)$.
	Indeed, post-composition with $f_t$ and pre-composition with $g_s$
	cannot increase the category.
	
	Interchanging the roles of $X_\bullet$ and $Y_\bullet$ and using
	$g_t\circ\eta_s^t\circ f_s
	\sim_c
	\iota_s^t$
	gives
	$\scat(\iota_s^t)
	\leq
	\scat(\eta_s^t)$.
	Therefore
	$\scat(\iota_s^t)
	=
	\scat(\eta_s^t)$,
	and the result follows from the definition of
	$\pscat$.
\end{proof}

Since Viteoris-Rips complexes are flag, we can use results from \Cref{sec:bounds} to establish bounds on $\pscat$. 
We start with a result that provides a lower bound using weighted essential simplicial category and follows from \Cref{prop:wEs-basic}. 

\begin{theorem}
\label{thm:persistent-wEs-lower-bound}
Let $X_\bullet\colon P\to\mathbf{sComp}$ be a simplicial filtration. 
Then, for every
$[s,t]\in\Int(P)$,
$$ \wEs(\iota_s^t) \leq \pscat_X([s,t]). $$
Moreover, if $\iota_s^t\not\sim *$, then
$$ \wEs(\iota_s^t) < \pscat_X([s,t]). $$
\end{theorem}


Here is another criterion that is useful for detecting lower bounds.

\begin{corollary}
\label{cor:persistent-wEs-detection}
Let $X_\bullet\colon P\to\mathbf{sComp}$ be a
simplicial filtration and let $s\leq t$. Suppose
that there exists a simplicial map
$F\colon X_t\to Q$ such that
$F\circ\iota_s^t\not\sim *.$
Then
$$
\pscat_X([s,t])\geq\Es(F).
$$
\end{corollary}

\subsection{A triangular persistence profile}
\label{sec:triangular-profile}

For a finite tower
\[
X_0\subseteq X_1\subseteq\cdots\subseteq X_n,
\]
the persistent simplicial LS-category can be displayed as the triangular
array
\[
\begin{array}{c|ccccc}
	&X_0&X_1&X_2&\cdots&X_n\\
	\hline
	X_0&
	\scat(X_0)&
	\scat(X_0\hookrightarrow X_1)&
	\scat(X_0\hookrightarrow X_2)&
	\cdots&
	\scat(X_0\hookrightarrow X_n)
	\\[2mm]
	X_1&
	&
	\scat(X_1)&
	\scat(X_1\hookrightarrow X_2)&
	\cdots&
	\scat(X_1\hookrightarrow X_n)
	\\[2mm]
	X_2&
	&
	&
	\scat(X_2)&
	\cdots&
	\scat(X_2\hookrightarrow X_n)
	\\
	\vdots&
	&
	&
	&
	\ddots&
	\vdots
	\\
	X_n&
	&
	&
	&
	&
	\scat(X_n)
\end{array}
\]
where the entry in position $(i,j)$, for $i\leq j$, is
$\pscat_{X}([i,j])$.

The diagonal records the pointwise simplicial LS-category, while the strictly upper triangular part records the categorical behavior of the transition maps. 
For $s\leq r\leq t$, \Cref{prop:persistent-composition}
implies that the row entries are non-increasing from left to right. 

\section{Stability}
\label{sec:stability}

We next study the stability of persistent simplicial LS-category. The.
appropriate notion of distance between simplicial filtrations is based on
interleavings. Interleavings and their variants are standard in persistence
theory; in the simplicial setting, persistence of towers of simplicial
complexes and corresponding stability questions are treated, for example,
by Dey and Wang \cite{DeyWang2022}. In our setting, the interleaving
relations are required to hold up to contiguity, in accordance with the
simplicial homotopy theory developed earlier. 

We work with simplicial towers indexed by $\mathbb{R}$. 
A simplicial tower
$X_\bullet=\{X_t\}_{t\in\mathbb{R}}$
consists of simplicial complexes $X_t$ together with simplicial inclusion
maps
$\iota^X_{s,t}:X_s\hookrightarrow X_t$, for  $s\leq t$,
satisfying
$\iota^X_{t,t}=\id_{X_t}$
and
$\iota^X_{t,u}\circ\iota^X_{s,t}
=
\iota^X_{s,u}$ for $
 s\leq t\leq u$.
We use analogous notation $\iota^Y_{s,t}$ for another simplicial tower
$Y_\bullet$.

The use of towers rather than only filtrations indexed by a finite
subset of $\mathbb{R}$ is convenient for formulating stability. 
The construction of persistent simplicial LS-category from
\Cref{sec:persistent-scat} applies to these towers without change.

\begin{definition}
	\label{def:simplicial-interleaving}
	Let $X_\bullet$ and $Y_\bullet$ be simplicial towers. For
	$\varepsilon\geq0$, an \emph{$\varepsilon$-interleaving} between
	$X_\bullet$ and $Y_\bullet$ consists of families of simplicial maps
	\[
	\phi_t:X_t\longrightarrow Y_{t+\varepsilon},
	\qquad
	\psi_t:Y_t\longrightarrow X_{t+\varepsilon},
	\]
	such that, for all $s\leq t$,
	\begin{align}
		\phi_t\circ\iota^X_{s,t}
		&\sim_c
		\iota^Y_{s+\varepsilon,t+\varepsilon}\circ\phi_s,
		\label{eq:interleaving-naturality-X}\\
		\psi_t\circ\iota^Y_{s,t}
		&\sim_c
		\iota^X_{s+\varepsilon,t+\varepsilon}\circ\psi_s,
		\label{eq:interleaving-naturality-Y}
	\end{align}
	and, for every $t\in\mathbb{R}$,
	\begin{align}
		\psi_{t+\varepsilon}\circ\phi_t
		&\sim_c
		\iota^X_{t,t+2\varepsilon},
		\label{eq:interleaving-X}\\
		\phi_{t+\varepsilon}\circ\psi_t
		&\sim_c
		\iota^Y_{t,t+2\varepsilon}.
		\label{eq:interleaving-Y}
	\end{align}
\end{definition}

The contiguity conditions in Definition~\ref{def:simplicial-interleaving}
are the natural simplicial analogue of the commutativity conditions in an ordinary interleaving. 
We deliberately do not require the diagrams to commute strictly. 
Since the category considered here is defined on contiguity classes of simplicial maps, requiring strict commutativity would impose an unnecessary dependence on the particular representatives of those classes.

The infimum of the parameters for which such an interleaving exists gives
the corresponding simplicial interleaving distance:
\[
d_I^{\mathrm{simp}}(X_\bullet,Y_\bullet)
=
\inf\left\{
\varepsilon\geq0:
X_\bullet\text{ and }Y_\bullet
\text{ are }\varepsilon\text{-interleaved}
\right\}.
\]

We now prove the fundamental inequality underlying the stability theorem.
The argument is based on pulling back a categorical cover along one of the interleaving maps.

\begin{theorem}
	\label{thm:categorical-interleaving}
	Suppose that $X_\bullet$ and $Y_\bullet$ are simplicial towers which are
	$\varepsilon$-interleaved. Then, for every $a\leq b$,
	\[
	\pscat_{X}([a,b+2\varepsilon])
	\leq
	\pscat_{Y}([a+\varepsilon,b+\varepsilon]).
	\]
	Similarly,
	\[
	\pscat_{Y}([a,b+2\varepsilon])
	\leq
	\pscat_{X}([a+\varepsilon,b+\varepsilon]).
	\]
\end{theorem}

\begin{proof}
Put $k= \pscat_{Y}([a+\varepsilon,b+\varepsilon])$.
By definition, there is a simplicial categorical cover
	\[
	Y_{a+\varepsilon}
	=
	U_0\cup\cdots\cup U_k
	\]
for the structure map $\iota^Y_{a+\varepsilon,b+\varepsilon}$. 
	Thus, for each $j$, the restricted map
$\left.
	\iota^Y_{a+\varepsilon,b+\varepsilon}
	\right|_{U_j}
	:
	U_j\longrightarrow Y_{b+\varepsilon}$
	is contiguous to a constant simplicial map.
	
	Define
	\[
	V_j:=\phi_a^{-1}(U_j)\subseteq X_a,
	\qquad 0\leq j\leq k.
	\]
	Since $\phi_a$ is simplicial and each $U_j$ is a simplicial subcomplex,
	each $V_j$ is a simplicial subcomplex of $X_a$. Moreover,
	$X_a=V_0\cup\cdots\cup V_k$.
	
	We claim that the structure map
	$\iota^X_{a,b+2\varepsilon}:X_a
	\longrightarrow X_{b+2\varepsilon}$
	is contiguous, on each $V_j$, to a constant map.
	
	First, by the factorization property of the tower,
	$\iota^X_{a,b+2\varepsilon}
	=
	\iota^X_{a+2\varepsilon,b+2\varepsilon}
	\circ
	\iota^X_{a,a+2\varepsilon}$.
	By the interleaving condition
	\eqref{eq:interleaving-X},
	$\iota^X_{a,a+2\varepsilon}
	\sim_c
	\psi_{a+\varepsilon}\circ\phi_a$.
	Consequently,
	$\iota^X_{a,b+2\varepsilon}
	\sim_c
	\iota^X_{a+2\varepsilon,b+2\varepsilon}
	\circ
	\psi_{a+\varepsilon}\circ\phi_a$.
	On the other hand, applying
	\eqref{eq:interleaving-naturality-Y} with
	$s=a+\varepsilon$ and $t=b+\varepsilon$ gives
	$\psi_{b+\varepsilon}\circ
	\iota^Y_{a+\varepsilon,b+\varepsilon}
	\sim_c
	\iota^X_{a+2\varepsilon,b+2\varepsilon}
	\circ
	\psi_{a+\varepsilon}$.
	
	Hence, by compatibility of contiguity with composition,
	\[
	\iota^X_{a,b+2\varepsilon}
	\sim_c
	\psi_{b+\varepsilon}
	\circ
	\iota^Y_{a+\varepsilon,b+\varepsilon}
	\circ
	\phi_a.
	\]
	Restricting above expression to $V_j$, and using
	$\phi_a(V_j)\subseteq U_j$, gives
	$\left.
	\iota^X_{a,b+2\varepsilon}
	\right|_{V_j}
	\sim_c
	\psi_{b+\varepsilon}
	\circ
	\left.
	\iota^Y_{a+\varepsilon,b+\varepsilon}
	\right|_{U_j}
	\circ
	\left.\phi_a\right|_{V_j}$.
	
	Since the middle map is contiguous to a constant map, the composition on
	the right is also contiguous to a constant map. Indeed, contiguity is
	preserved under pre- and post-composition by simplicial maps.
	
	Thus every $V_j$ is categorical for the structure map
	$\iota^X_{a,b+2\varepsilon}$.
	The cover
	$X_a=V_0\cup\cdots\cup V_k$
	therefore shows that
	\[
	\pscat_{X}([a,b+2\varepsilon])
	\leq k
	=
	\pscat_{Y}([a+\varepsilon,b+\varepsilon]).
	\]
	
	The second inequality follows by interchanging $X_\bullet$ and
	$Y_\bullet$ and using the same argument with the maps $\psi_t$.
\end{proof}

\begin{remark}
	In the proof of \Cref{thm:categorical-interleaving}, the sets $V_j$ are categorical in the simplicial
	sense: the restricted structure map is contiguous to a constant map.
	We use this terminology deliberately. No assertion that $V_j$ is
	contractible as an ordinary topological space is required for the
	argument.
\end{remark}

The two inequalities in Theorem~\ref{thm:categorical-interleaving} can be expressed using an erosion distance between persistent invariants. 
For functions
\[
F,G:\operatorname{Int}(\mathbb{R})\longrightarrow\mathbb{N}_0,
\]
define
\[
d_E(F,G)
=
\inf\left\{
\varepsilon\geq0:
\begin{array}{l}
	F([a,b+2\varepsilon])
	\leq G([a+\varepsilon,b+\varepsilon]),\\[2mm]
	G([a,b+2\varepsilon])
	\leq F([a+\varepsilon,b+\varepsilon])
\end{array}
\text{ for all }a\leq b
\right\}.
\]
Equivalently, this is the smallest parameter shift for which the two
persistent invariants satisfy the pair of comparison inequalities arising
from an $\varepsilon$-interleaving.

\begin{theorem}
	\label{thm:stability}
	For simplicial towers $X_\bullet$ and $Y_\bullet$,
	\[
	d_E\bigl(
	\pscat_{X},
	\pscat_{Y}
	\bigr)
	\leq
	d_I^{\mathrm{simp}}(X_\bullet,Y_\bullet).
	\]
\end{theorem}

\begin{proof}
	Let $\varepsilon>d_I^{\mathrm{simp}}(X_\bullet,Y_\bullet)$. By the
	definition of the simplicial interleaving distance, there is an
	$\varepsilon$-interleaving between $X_\bullet$ and $Y_\bullet$. Theorem
	\ref{thm:categorical-interleaving} then gives, for every $a\leq b$,
	\[
	\pscat_{X}([a,b+2\varepsilon])
	\leq
	\pscat_{Y}([a+\varepsilon,b+\varepsilon])
	\
	\text{ and }
	\
	\pscat_{Y}([a,b+2\varepsilon])
	\leq
	\pscat_{X}([a+\varepsilon,b+\varepsilon]).
	\]
	Hence
	\[
	d_E\bigl(
	\pscat_{X},
	\pscat_{Y}
	\bigr)
	\leq\varepsilon.
	\]
	Taking the infimum over all
	$\varepsilon>d_I^{\mathrm{simp}}(X_\bullet,Y_\bullet)$ gives the result.
\end{proof}

The stability theorem is the simplicial analogue of the stability of
persistent LS-category established by M\'emoli, Stefanou, and Zhou
\cite{MSZ24}. Their persistent LS-category is obtained by applying the
ordinary LS-category of maps to the transition maps of a persistent
space, and they prove the corresponding erosion-distance bound in terms
of an interleaving distance. Our result replaces continuous maps and
ordinary homotopy by simplicial maps and contiguity. In particular, the
stability statement is obtained entirely within the simplicial
framework, without passing to geometric realizations.


\section{Examples}
\label{sec:examples}

We illustrate the persistent simplicial LS-category through some
examples. 
They emphasize the distinction between the pointwise simplicial LS-category of the members of a tower and the simplicial LS-category of its transition maps.

\subsection{A simplicial model of the sphere}
\label{sec:example-sphere}
We begin with a particularly transparent example. Let
\[
M=\{\pm e_1,\pm e_2,\pm e_3\}\subset\mathbb{R}^3
\]
with the Euclidean metric. Two distinct points of $M$ are either antipodal, in which case their distance is $2$, or non-antipodal, in which case their distance is $\sqrt{2}$. Thus the Vietoris--Rips filtration has three distinct stages:
\[
K_r=
\begin{cases}
	K_0,&0<r<\sqrt{2},\\
	K_1,&\sqrt{2}\leq r<2,\\
	K_2,&r\geq2.
\end{cases}
\]

It is straightforward to check that $K_0$ consists of six isolated vertices, $K_1$ is the boundary of the octahedron hence a $2$-sphere and $K_2$ is the $5$-simplex, hence contractible.

The diagonal part of the persistent simplicial LS-category matrix is therefore
\[
\pscat(0,0)=5,\qquad
\pscat(1,1)=1,\qquad
\pscat(2,2)=0.
\]

The off-diagonal values are more informative. Consider first the inclusion
$\iota_{01}\colon K_0\hookrightarrow K_1$.
Although $K_0$ has category $5$, this particular map is simplicially null-homotopic. 
Indeed, choose a vertex $v_0\in K_1$. 
Since the one-skeleton of the octahedron is connected, every vertex $v\in K_0$ can be joined to $v_0$ by an edge path in $K_1$. Moving the image of each vertex of $K_0$ successively along such a path gives a sequence of simplicial maps in which consecutive maps are contiguous.  
Consequently,
\[
\scat(\iota_{01})=0.
\]

The same conclusion for the next inclusion is immediate because the target is a simplex:
\[
\iota_{12}\colon K_1\hookrightarrow K_2=\Delta^5
\]
is contiguous to a constant map. Hence
\[
\scat(\iota_{12})=0.
\]
By composition, the map $K_0\hookrightarrow K_2$ is also categorical.

Thus, with the filtration indexed by the three distinct scales $0<r<\sqrt{2}$, $\sqrt{2}\leq r<2$, and $r\geq2$, the persistent simplicial LS-category matrix is
\[
\pscat=
	\begin{pmatrix}
		1&0&0\\
		&1&0\\
		& &0
	\end{pmatrix}.
\]

\subsection{The real projective plane}
\label{sec:example-rp2}


We give a small explicit Vietoris--Rips example in which the simplicial LS-category is $2$ at one scale, but the corresponding persistence map is already simplicially null-homotopic at the next scale. This illustrates concretely the difference between the pointwise invariant $K \mapsto \scat(K)$ and the map-level invariant used in persistent simplicial LS-category.
The computer algebra system SageMath \cite{sage} was used to work out the barycentric subdivision and homology calculations.

Let $T$ be the standard six-vertex triangulation of $\mathbb{R}P^2$, with vertex set $\{1,\ldots,6\}$ and facets
$$ 123,\ 124,\ 135,\ 146,\ 156,\ 236,\ 245,\ 256,\ 345,\ 346. $$

Thus $T$ has $6$ vertices, $15$ edges, and $10$ triangles. Put $K=\operatorname{sd}(T)$, and let $G=K^{(1)}$ be its one-skeleton. We equip $V(K)$ with the shortest-path metric of $G$ and write
$
K_r=\operatorname{VR}(V(K);r).
$

Since barycentric subdivisions are flag complexes, $K_1=\operatorname{Cl}(G)=\operatorname{sd}(T)$. The complex $K_1$ has $31$ vertices, corresponding to the nonempty faces of $T$.

The graph $G$ has diameter $3$. Consequently $K_3$ is the full simplex $\Delta^{30}$, and the relevant part of the filtration is
$$
K_1 \subseteq K_2=\operatorname{Cl}(G^2) \subseteq K_3=\Delta^{30}.
$$

Since $K_1$ is a subdivision of $\mathbb{R}P^2$, subdivision invariance gives
$\scat(K_1)=\operatorname{cat}(\mathbb{R}P^2)=2$, where we use the normalized convention. Indeed, if $a\in H^1(\mathbb{R}P^2;\mathbb{F}_2)$ is the standard generator, then $a^2\neq 0$, giving the lower bound $2$, while the usual upper bound gives equality. Hence
$$
\pscat(1,1)=2.
$$

The scale-two complex is considerably larger. Direct enumeration of the cliques of $G^2$ gives
$$
f(K_2)=(31,330,1600,4070,6174,5993,3830,1605,425,67,6).
$$

A computation of its simplicial homology over $\mathbb{F}_2$ gives
$$
H_i(K_2;\mathbb{F}_2)\cong
\begin{cases}
	\mathbb{F}_2,&i=0,2,3,\\
	0,&\text{otherwise}.
\end{cases}
$$

Thus $K_2$ is far from contractible. Nevertheless, the particular map $K_1\hookrightarrow K_2$ is simplicially null-homotopic.

To see this, recall that the vertices of $K_1=\operatorname{sd}(T)$ are the nonempty faces of $T$. Define a vertex map
$$
s\colon V(K_1)\longrightarrow V(T)\subseteq V(K_1),
\qquad
s(F)=\min F,
$$

where $1<2<\cdots<6$. The key feature of the chosen triangulation is that its one-skeleton is the complete graph $K_6$. Hence any two vertices $u,v\in V(T)$ have distance $2$ in $G$, via
$$
u\longleftrightarrow \{u,v\}\longleftrightarrow v.
$$

We first check that $s\colon K_1\to K_2$ is simplicial. A simplex of $K_1$ is a chain $F_0\subsetneq\cdots\subsetneq F_k$ of nonempty faces of $T$. The vertices $s(F_0),\ldots,s(F_k)$ all belong to $V(T)$, and any two of them have distance at most $2$ in $G$. Thus they form a clique in $G^2$, and hence a simplex of $K_2$.

In fact, $s$ is contiguous to the inclusion $\iota_{12}\colon K_1\hookrightarrow K_2$. Let $\sigma=\{F_0\subsetneq\cdots\subsetneq F_k\}$ be a simplex of $K_1$. The vertices in $\iota_{12}(\sigma)$ are already pairwise adjacent in $G$, while the vertices in $s(\sigma)$ are pairwise at distance at most $2$ in $G^2$. For a mixed pair $F_i,s(F_j)$, if $F_j\subseteq F_i$, then $s(F_j)\in F_i$, so the two corresponding vertices are adjacent in $G$. If $F_i\subsetneq F_j$, then
$$
s(F_j)\longleftrightarrow F_j\longleftrightarrow F_i
$$

is a path of length $2$ in $G$. Thus every pair of vertices in $\iota_{12}(\sigma)\cup s(\sigma)$ is at distance at most $2$, so this union is a simplex of $K_2$. Therefore
$
\iota_{12}\sim_c s.
$

Finally, let $c_1\colon K_1\to K_2$ be the constant map with value $1$. Since every vertex in the image of $s$ is a vertex of $T$, and $T^{(1)}=K_6$, the same distance-$2$ argument shows that $s\sim_c c_1$. Hence
$$
\iota_{12}\sim_c s\sim_c c_1,
$$
and consequently the simplicial LS-category of the inclusion $\iota_{12}$ is zero. 
Thus the first row of the persistent simplicial LS-category matrix is
$$ {\pscat(1,-)=(2,0,0).} $$

The last zero follows from $K_3=\Delta^{30}$.
It is worth emphasizing that the vanishing of $\scat(\iota_{12})$ does not follow merely from the homology calculation. In fact, $K_2$ has nontrivial homology in dimensions $2$ and $3$. What vanishes is the categorical complexity of the specific persistence map $K_1\hookrightarrow K_2$. The mod-$2$ fundamental class of $K_1$, which generates $H_2(K_1;\mathbb{F}_2)$, also dies in $K_2$; however, the stronger statement is the explicit contiguity
$\iota_{12}\sim_c c_1$.

This example therefore gives a particularly clean illustration of the distinction between pointwise and map-level persistence:
$$
\scat(K_1)=2,
\qquad
\scat(K_1\hookrightarrow K_2)=0.
$$

A complex may retain substantial topology at a later scale while the particular topology carried forward by the persistence map has already become categorically trivial.

\section{Some More Persistent invariants \& concluding remarks}
\label{sec:conclude}
In this section, we discuss further extensions of the persistent
framework developed in this paper. In particular, we introduce
persistent weighted essential simplicial category and persistent
discrete topological complexity, highlighting how the map-level
invariants developed earlier can be adapted to these settings.
We conclude with some remarks on the broader scope of the theory
and several directions for future research.

\subsection{Persistent weighted essential category}

We next define the persistent version of the
weighted essential simplicial category.

\begin{definition}
\label{def:persistent-wEs}
Let $X_\bullet\colon P\to\mathbf{sComp}$ be a
simplicial filtration. The
\emph{persistent weighted essential simplicial
category} of $X_\bullet$ is the function
$$ \pwEs_X\colon\Int(P)\longrightarrow \mathbb Z_{\geq 0} \ \text{ defined by } \ \pwEs_X([s,t]) = \wEs(\iota_s^t), \quad s\leq t. $$
\end{definition}

Thus, $\pwEs_X$ measures the weighted essential
category of the structure maps of the filtration.
We now establish the basic stability properties of
the persistent weighted essential simplicial category.
The first result follows from the functoriality of
the filtration and the composition inequality for
$\wEs$.

\begin{theorem}
\label{thm:persistent-wEs-composition}
Let $X_\bullet\colon P\to\mathbf{sComp}$ be a
simplicial filtration. For any $s\leq t\leq u$
in $P$, we have
$$
\pwEs_X([s,u])
\leq
\min\{\pwEs_X([s,t]),\pwEs_X([t,u])\}.
$$
\end{theorem}

\begin{proof}
By the functoriality of $X_\bullet$, we have
$\iota_s^u=\iota_t^u\circ\iota_s^t.$
Therefore, by Theorem~\ref{thm:wEs-composition},
$$
\wEs(\iota_s^u)
\leq
\min\{\wEs(\iota_s^t),\wEs(\iota_t^u)\}.
$$
The result now follows from
Definition~\ref{def:persistent-wEs}.
\end{proof}

\begin{corollary}
\label{cor:persistent-wEs-chain}
Let
$s_0\leq s_1\leq\cdots\leq s_n$
be a chain in $P$. Then
$$
\pwEs_X([s_0,s_n])
\leq
\min\left\{
\pwEs_X([s_{i-1},s_i])
\mid 1\leq i\leq n
\right\}.
$$
\end{corollary}

\begin{proof}
This follows by repeated application of
Theorem~\ref{thm:persistent-wEs-composition}.
\end{proof}

We next establish stability under strong homotopy
equivalences of filtrations.

\begin{theorem}
\label{thm:persistent-wEs-equivalence}
Let $X_\bullet,Y_\bullet\colon P\to\mathbf{sComp}$
be strongly homotopy equivalent filtrations.
Then, for every $[s,t]\in\Int(P)$,
$$
\pwEs_X([s,t])=\pwEs_Y([s,t]).
$$
\end{theorem}

\begin{proof}
By naturality of the transformations $a$ and $b$,
we have
$a_t\circ\iota_s^t(X)
=
\iota_s^t(Y)\circ a_s$
and
$b_t\circ\iota_s^t(Y)
=
\iota_s^t(X)\circ b_s.$

Here, we have written $\iota_s^t(X)$ and
$\iota_s^t(Y)$ to distinguish the structure maps
of the two filtrations.
By Theorem~\ref{thm:wEs-composition},
$\wEs(\iota_s^t(Y)\circ a_s)
\leq
\wEs(\iota_s^t(Y)).$
Using naturality and Proposition~\ref{prop:wEs-basic},
we obtain
$\wEs(\iota_s^t(X)\circ b_s)
\leq
\wEs(\iota_s^t(Y)).$
More directly, the second naturality relation gives
$$
\wEs(\iota_s^t(X))
=
\wEs(b_t\circ\iota_s^t(Y))
\leq
\wEs(\iota_s^t(Y)).
$$
Interchanging $X_\bullet$ and $Y_\bullet$ gives
the reverse inequality. Hence
$\wEs(\iota_s^t(X))
=
\wEs(\iota_s^t(Y)),$
which proves the assertion.
\end{proof}

We establish the stability of persistent
weighted essential simplicial category.

\begin{theorem}
\label{thm:wEs-interleaving-stability}
Let $X_\bullet$ and $Y_\bullet$ be two simplicial
towers which are $\varepsilon$-interleaved. Then,
for every $s\leq t$,
\[
\wEs(\iota^X_{s,t+2\varepsilon})\leq
\wEs(\iota^Y_{s+\varepsilon,t+\varepsilon}), 
\ \text{ and } \
\wEs(\iota^Y_{s,t+2\varepsilon})
\leq
\wEs(\iota^X_{s+\varepsilon,t+\varepsilon}).
\]
\end{theorem}

\begin{proof}
We prove the first inequality. By the interleaving
condition, we have
$$
\iota^X_{s,t+2\varepsilon}
\sim
\psi_{t+\varepsilon}\circ\phi_t
\circ\iota^X_{s,t}.
$$
Using the naturality, we obtain
$\iota^X_{s,t+2\varepsilon}
\sim
\psi_{t+\varepsilon}\circ
\iota^Y_{s+\varepsilon,t+\varepsilon}
\circ\phi_s.$
Applying the composition inequality
Theorem~\ref{thm:wEs-composition} twice, together
with the invariance of $\wEs$ under contiguity, gives
$\wEs(\iota^X_{s,t+2\varepsilon})
\leq
\wEs(\iota^Y_{s+\varepsilon,t+\varepsilon}).$
The second inequality follows symmetrically, using
the interleaving condition
and the naturality of $\psi$.
\end{proof}

\subsection{Persistent simplicial (or discrete) topological complexity }
\label{subsec: pers simplicial-TC-maps}
We now develop the persistent analogue of simplicial topological
complexity.  The construction follows the same categorical philosophy
as persistent simplicial LS-category, but the local categorical objects
are now subcomplexes of a categorical product.  Our approach is based on the notion of discrete topological complexity
introduced by Fern\'andez-Ternero, Mac\'ias-Virg\'os, Minuz, and Vilches
\cite{FernandezTerneroMaciasVirgosMinuzVilches2018}. We note that an
alternative notion of simplicial topological complexity, defined using
barycentric subdivisions, was developed by Gonz\'alez
\cite{gonzalez2017simplicial}. 
Although our focus is exclusively on the
discrete topological complexity framework, we shall refer to this notion
as simplicial topological complexity throughout the paper, for the sake
of consistency and to maintain the flow of the exposition.

Throughout this section, $K^2$ denotes the categorical product
$K\Pi K$ of a simplicial complex $K$ with itself.  We write
$\Delta_K\colon K\longrightarrow K^2$
for the diagonal simplicial map.  If
$\Omega\subseteq K^2$ is a subcomplex, its inclusion will be denoted by
$\iota_\Omega\colon \Omega\hookrightarrow K^2$.

We first recall the notion of 
discrete topological complexity from simplicial
complexes to simplicial maps, which was introduced in \cite{datta2026discrete}.  This map-level formulation is the
appropriate one for persistence.

Let
$f\colon K\longrightarrow L$
be a simplicial map.  We write
$f^2=f\times f\colon K^2\longrightarrow L^2$
for the induced map on categorical products.

\begin{definition}
	A subcomplex $\Omega\subseteq K^2$ is called
	\emph{$f$-Farber} if there exists a simplicial map
	$\sigma\colon \Omega\longrightarrow L$
	such that
	$\Delta_L\circ\sigma
	\sim_c
	f^2\circ\iota_\Omega$.
\end{definition}

Thus, on an $f$-Farber subcomplex, the map $f^2$ is contiguous to a
map which factors through the diagonal of $L$.  This is the simplicial
analogue of the local motion-planning condition underlying
topological complexity.

\begin{definition}
	Let $f\colon K\to L$ be a simplicial map.  The
	\emph{simplicial topological complexity of $f$} is
	\[
	\sTC(f)
	=
	\min\left\{
	k\geq 0:
	K^2=\Omega_0\cup\cdots\cup\Omega_k,
	\quad
	\Omega_i\text{ is $f$-Farber for every }i
	\right\}.
	\]
	If no such finite cover exists, we set
	$\sTC(f)=\infty$.
\end{definition}

When $f=\id_K$, the preceding definition reduces to the
usual notion of discrete topological complexity.  Indeed, the
condition on $\Omega\subseteq K^2$ becomes
$\Delta_K\circ\sigma
\sim_c
\iota_\Omega$,
which is precisely the condition defining a Farber subcomplex in
\cite{FernandezTerneroMaciasVirgosMinuzVilches2018}.

It is straightforward to observe that the simplicial topological complexity of the identity map coincides with the discrete topological complexity of the underlying simplicial complex. More precisely
\[\sTC(\id_K)
	=
	\sTC(K).
	\]


The map-level formulation also behaves naturally with respect to
contiguity.

\begin{proposition}[{\cite[Proposition 3.3]{datta2026discrete}}]
	Let $f,g\colon K\to L$ be simplicial maps.  If
	$f\sim_c g$,
	then
	\[
	\sTC(f)=\sTC(g).
	\]
	\label{prop:sTC-contiguity}
\end{proposition}

The fundamental composition property is the following.

\begin{proposition}[{\cite[Proposition 3.5]{datta2026discrete}}]
	Let $K\xrightarrow{f}L\xrightarrow{g}M$
	be simplicial maps.  Then
	\[
	\sTC(g\circ f)
	\leq
	\min\left\{
	\sTC(f),
	\sTC(g)
	\right\}.
	\]
	\label{prop:sTC-composition}
\end{proposition}

The preceding propositions show that $\sTC$ has the same categorical-invariant structure that underlies persistent topological complexity in the continuous setting \cite{MSZ24,MZ25}.  
In particular, the identity property and the composition inequality will allow us to evaluate $\sTC$ on the structure maps of a simplicial tower.

Before introducing the persistent analog we mention its relationship with the simplicial LS-category. 
Denote by $f^2$ the map from $k^2 \to L^2$ by extending $f$ to the categorical product. 

\begin{theorem}[{\cite[Theorems 3.8, 3.10]{datta2026discrete}}]
    Let $f:K\to L$ be a simplicial map. Then 
    \[\scat(f)\leq \sTC(f). \]
    Moreover, if $L$ is edge-path connected then 
    \[\sTC(f) \leq \scat(f^2). \]
\end{theorem}

Let $X_\bullet=\{X_t\}_{t\in\mathbb{R}}$ be a simplicial tower, with structure maps $\iota^X_{s,t}\colon X_s\longrightarrow X_t,\; s\leq t$. 

\begin{definition}
	The \emph{persistent simplicial topological complexity} of
	$X_\bullet$ is the function
	\[
	\psTC_X
	\colon
	\operatorname{Int}(\mathbb{R})\longrightarrow
	\mathbb{N}\cup\{\infty\}
	\]
	defined by
	\[
	\psTC_X([a,b])
	=
	\sTC
	\left(
	\iota^X_{a,b}
	\colon X_a\longrightarrow X_b
	\right).
	\]
\end{definition}

Thus, as with persistent simplicial LS-category, the persistent invariant is obtained by applying the map-level invariant to the structure map between the two endpoints of an interval.
The diagonal of the interval poset recovers the ordinary discrete topological complexity.

\begin{proposition} 	\label{prop:pTC-diagonal}
	For every $t$,
 $\psTC_X([t,t]) = \sTC(X_t)$. 	
\end{proposition}

The composition property of $\sTC$ immediately gives
the basic monotonicity relation for intervals.

\begin{proposition}\label{prop:pTC-composition}
If $a\leq b\leq c$,
	then
\[ \psTC_X([a,c]) \leq \min\left\{ 	\psTC_X([a,b]), \psTC_X([b,c]) \right\}. 	\]
\end{proposition}

More generally, if
$[a,b]\subseteq[c,d]$,
then
\[
\psTC_X([c,d])
\leq
\psTC_X([a,b]).
\]
Indeed, $\iota^X_{c,d}
=
\iota^X_{b,d}
\circ
\iota^X_{c,b}$
after inserting the appropriate structure maps whenever
$c\leq a\leq b\leq d$.  Thus persistent simplicial topological
complexity is antitone with respect to inclusion of intervals.

We now prove the stability of persistent simplicial topological
complexity.  The argument follows the general categorical-invariant
perspective developed for persistent invariants
\cite{MSZ24} and the corresponding stability theory
for persistent topological complexity
\cite{MZ25}.  In the present setting, however, the proof is
carried out directly using simplicial maps, contiguity, and Farber
subcomplexes.

Suppose that there two simplicial towers $X_\bullet, Y_\bullet$, that are $\varepsilon$-interleaved by simplicial maps
\[
\phi_t\colon X_t\longrightarrow Y_{t+\varepsilon},
\ \ 
\psi_t\colon Y_t\longrightarrow X_{t+\varepsilon}.
\]

We first establish the one-sided inequality from such an
interleaving.

\begin{lemma} \label{lem:pTC-one-sided}
	Suppose that $X_\bullet$ and $Y_\bullet$ are
	$\varepsilon$-interleaved.  Then, for every $a\leq b$,
\[ \psTC_X([a,b+2\varepsilon]) \leq  \psTC_Y([a+\varepsilon,b+\varepsilon]).	\]
\end{lemma}

The reverse inequality follows by interchanging the two towers.

\begin{theorem}\label{thm:persistent-simplicial-TC-stability}
	Let $X_\bullet$ and $Y_\bullet$ be simplicial towers. Then
\[ d_E\bigl( \psTC_X, \psTC_Y \bigr) \leq d_I^{\mathrm{simp}}(X_\bullet,Y_\bullet). \]
\end{theorem}

\begin{remark}
	The proof of Theorem~\ref{thm:persistent-simplicial-TC-stability}
	has the same categorical structure as the stability proof for
	persistent simplicial LS-category.  The role of a categorical
	subcomplex is now played by a Farber subcomplex of the categorical
	product.  Given an interleaving map
	$\phi_a\colon X_a\to Y_{a+\varepsilon}$,
	the relevant cover is pulled back along
	$\phi_a^2\colon X_a^2\to Y_{a+\varepsilon}^2$.
	The resulting local sections are then transported to
	$X_{b+2\varepsilon}$ using $\psi_{b+\varepsilon}$.  Thus the
	stability mechanism is intrinsic to the simplicial category and
	does not require passage to geometric realizations.
\end{remark}

\subsection{Concluding remarks}
We have developed a framework for extending simplicial LS-category of maps to simplicial filtrations. 
By associating to a filtration an upper-triangular matrix whose entries record the simplicial category of the inclusion (structural) maps between filtration levels, we obtain a description of the evolution of categorical complexity throughout the filtration. 
In particular, in the context of flag complexes,  bounds for the simplicial LS-category offer a first approach towards the effective computation of the resulting matrices, particularly in situations where exact computations are difficult.

The invariants considered here offer a perspective on persistent structures that is complementary to persistent homology. 
Whereas persistent homology records the evolution of homological features under the maps of a filtration, the persistent simplicial LS-category matrix measures the categorical complexity of these maps. 
It is therefore natural to ask whether persistent simplicial LS-category can distinguish filtrations that have identical persistent homology data, and what additional homotopy-theoretic information it might capture. 
In particular, understanding the relationship between   $\pscat$ and persistent cohomology, including the role of cup-length and other cohomological lower bounds, is an interesting direction for further investigation.

Several questions remain open. On the computational side, strong
collapses and reductions to minimal strong-homotopy representatives
may provide effective ways of simplifying the complexes and maps
involved in the computation of $\pscat$. Developing algorithms for
identifying categorical subcomplexes and obtaining sharper bounds
is another important problem. On the theoretical side, understanding
the extent to which the $\pscat$ matrix is determined by or
distinguishes persistent homological data is a natural next step.
Finally, analogous constructions for other categorical invariants,
such as simplicial topological complexity, may provide a broader
framework for studying categorical aspects of persistent topology.
In particular, it would be interesting to develop a theory of
persistent simplicial topological complexity based on the
subdivision approach of Gonz\'alez \cite{gonzalez2017simplicial},
thereby exploring a different simplicial framework for topological
complexity in the setting of persistence.

\vspace{.5cm}

\noindent\textbf{Acknowledgements}: 
Navnath Daundkar gratefully acknowledge the support of DST–INSPIRE Faculty  Fellowship (Faculty Registration No. IFA24-MA218), as well as Industrial Consultancy and Sponsored Research (IC\&SR), Indian Institute of Technology Madras for the New Faculty Initiation Grant (RF25261395MANFIG009294).
Priyavrat Deshpande is partially supported by a grant from the Infosys Foundation.

\vspace{.3cm}

\noindent\textbf{AI declaration}: ChatGPT Go was used initially for ideation, to decide the flow of the paper. 
The SageMath code used to work out the examples was also developed using ChatGPT Go. 
The final writeup, including the structure of the arguments, has been developed by the authors, who take full responsibility for the content of the paper.

\bibliographystyle{abbrv}
\bibliography{ref}
	
\end{document}